\documentclass[11pt,reqno]{amsart}

\usepackage[margin=1.15in]{geometry}
\usepackage{amsmath,amssymb,amsthm}
\usepackage{mathtools}
\usepackage{booktabs}
\usepackage{tikz}
\usepackage{dynkin-diagrams}

\usepackage{xcolor}
\definecolor{darkred}{rgb}{0.45,0,0}
\definecolor{darkblue}{rgb}{0.2, 0.2, 0.9}
\definecolor{darkorange}{rgb}{0.8, 0.4, 0.1}
\definecolor{darkgreen}{rgb}{0.2, 0.7, 0.2}
\definecolor{brickred}{rgb}{0.9,0,0}
\definecolor{pink}{rgb}{0.95, 0.6, 0.7}
\definecolor{palepink}{rgb}{0.98, 0.85, 0.88}
\definecolor{palepurple}{rgb}{0.92, 0.85, 0.95}

\definecolor{shadecolor}{rgb}{1,0.8,0.3}
\definecolor{myurlcolor}{rgb}{0.5,0,0}
\definecolor{mycitecolor}{rgb}{0,0,0.9}
\definecolor{myrefcolor}{rgb}{0,0,0.8}
\definecolor{hyperrefcolor}{rgb}{0.5,0,0}

\usepackage{listings}
\usepackage[
    colorlinks,
    citecolor=blue,
    urlcolor=darkred,
    final,
    hyperindex,
    pagebackref,
    linkcolor = darkblue
]{hyperref}

\newcommand{\define}[1]{{\bf \boldmath{#1}}\index{#1}}

\newtheorem{theorem}{Theorem}[section]
\newtheorem{proposition}[theorem]{Proposition}
\newtheorem{lemma}[theorem]{Lemma}

\theoremstyle{definition}

\theoremstyle{remark}
\newtheorem{remark}[theorem]{Remark}

\numberwithin{equation}{section}
\newcommand{\C}{\mathbb{C}}
\newcommand{\R}{\mathbb{R}}
\newcommand{\Oct}{\mathbb{O}}
\newcommand{\OP}{\mathbb{O}\mathbb{P}^2}
\newcommand{\GF}{\mathrm{GF}}
\newcommand{\AG}{\mathrm{AG}}
\newcommand{\Herm}{\mathrm{Herm}}
\newcommand{\Mat}{\mathrm{Mat}}
\newcommand{\F}{\mathrm{F}_4}
\newcommand{\Id}{I}                                 
\DeclareMathOperator{\tr}{tr}
\DeclareMathOperator{\re}{Re}
\newcommand{\ip}[1]{\langle #1 \rangle}             
\newcommand{\conj}[1]{\overline{#1}}
\newcommand{\sqrtm}{\sqrt{-3}}

\title[From GF(27) to a tight 2-design in the Cayley plane]%
      {From GF(27) to a tight 2-design\\ in the Cayley plane}
\author{Benjamin Nasmith}
\address{Stonewall, MB, Canada}
\email{bnasmith@proton.me}

\begin{document}

\begin{abstract}
The Cayley plane contains tight $2$-designs that are also maximal simplices: sets of $27$ points with all pairwise
inner products equal to $4/13$. Cohn, Kumar and Minton proved this with computer
assistance, but their proof does not give exact coordinates for any example. We construct an example
by hand from the finite field $\GF(27)$. The elements of this field are the points of
the affine space $\AG(3,3)$, whose $117$ lines are the sets of three distinct elements
that add to zero. The arithmetic of the field colours these lines with the three cube
roots of unity. From this colouring we construct a symmetric trilinear form on a vector
space with basis vectors indexed by $\GF(27)$. The corresponding cubic form
is the determinant of the Albert algebra. In this basis, the points of the Cayley plane
are the solutions of one quadratic equation for each element of the field, and a highly
symmetric solution gives a tight $2$-design. 
\end{abstract}

\maketitle

\section{Introduction}
\label{sec:intro}

Spheres and projective spaces (over $\R$, $\C$, $\mathbb{H}$, $\Oct$) form
the rank $1$ compact symmetric spaces \cite{Hog92}, the compact
and connected two-point homogeneous spaces \cite{Wan52}, and the manifolds of primitive
idempotents of the simple Euclidean Jordan algebras \cite{FK94}. The Cayley plane $\OP$ is the exceptional member of
this family and can be constructed as the primitive idempotents of the
exceptional Euclidean Jordan algebra $\Herm(3,\Oct)$, also known as the Albert algebra.
In what follows, a \define{design} is a finite set of points in one of these spaces. 

A design has \define{strength} $t$ and is called a $t$-design when the
average of any polynomial of degree at most $t$ over the whole space equals the average over the points of the design. 
The number of points in a $t$-design has a lower bound that
depends on $t$.
A $t$-design that attains this lower bound is called \define{tight}. The \define{angle set} of a design
is the set of inner products between its distinct points. Any given angle set gives an
upper bound on the cardinality of any possible design with those angles. 
A tight design attains this upper bound as well. That is, a tight $t$-design is as
\textit{small} as possible for strength $t$ and as \textit{large} as possible for its angle set \cite{Hog82}. 
Although $t$-designs are common, tight $t$-designs are rare.


Apart from the trivial case $t = 1$, a tight $t$-design in the Cayley plane has $t = 2$ or
$t = 5$ \cite{Hog84, Hog89}. A tight $5$-design exists \cite{Coh83} and is unique up to isometry \cite[Theorem~5.6]{Hoh26}.
This design is well studied, with $819$ points and  inner products $0$, $\tfrac14$ and $\tfrac12$ \cite{Hog82, Coh83, Nas22, Nas23, Hoh26}.
A tight $2$-design in $\OP$ has $27$ points and all of its
pairwise inner products equal $4/13$ \cite{Hog84}. 
Cohn, Kumar and Minton proved that such designs
exist, with a computer-assisted argument that did not yield any examples with exact coordinates
\cite[Theorem~5.9]{CKM16}. Unlike the tight $5$-design, these designs are not unique up to
isometry. Near the one they find, there is a $56$-dimensional family of them.
In this paper we construct an example from the finite
field $\GF(27)$, following steps that can be verified by hand.

Our construction of a tight $2$-design in $\OP$ proceeds by three steps:
\begin{enumerate}
\item \textbf{Colour the lines of a finite field.} (Section~\ref{sec:lines}) The $27$ elements of $\GF(27)$ are the
  points of the affine space $\AG(3,3)$, which has $117$ lines. We use finite field arithmetic to assign each line one of three colours: $1$, $\omega$, $\omega^2$, where
  $\omega = e^{2\pi i/3}$.
\item \textbf{Construct the Albert algebra.} (Section~\ref{sec:form}) We define a complex vector space with basis vectors $\{e_x \mid x \in \GF(27)\}$.
We then construct a symmetric trilinear form $\ip{p,q,r}$ on this basis by assigning each point of $\AG(3,3)$ the weight $1$, and
  each line the weight $-\tfrac12$ times its colour.
  We construct an algebra with identity $e_0$ from the trilinear form, with a real subspace $J$ of dimension $27$ closed under the product.
  We then give an explicit linear map that carries $J$ to the hermitian $3 \times 3$ matrices over the
  octonions, and the cubic form $\ip{p,p,p}$ to the determinant. So $J$ is the Albert algebra
  $\Herm(3,\Oct)$ (Appendix~\ref{sec:explicit}).
\item \textbf{Construct the points of a tight $2$-design.} (Section~\ref{sec:designs}) The points of $\OP$ are the
  elements $p \in J$ of trace $1$ with $\ip{p,p,q} = 0$ for all $q$. This is one quadratic
  equation for each element of $\GF(27)$. As a warm-up, the
  solutions supported on a single line through $0$ give a $2$-design of $39$ points. A
  solution spread evenly over all $13$ lines through $0$ gives a single point, and its
  images under the $27$ additive characters of $\GF(27)$ form a tight $2$-design.
\end{enumerate}

In quantum information theory, a tight $2$-design in $\C\mathbb{P}^{d-1}$ is known as a
SIC-POVM, or SIC for short. It consists of $d^2$ equiangular lines in $\C^d$
\cite{RBSC04}. A tight $2$-design in $\OP$ is an octonionic analogue, as Cohn, Kumar and
Minton point out \cite{CKM16}. SICs are usually constructed as the orbit of a single
vector, called a fiducial vector, under a Weyl--Heisenberg group. Stacey, who has found
several links between exceptional SICs and the octonions \cite{Sta17, Sta21}, asks whether
$27$ equiangular lines in $\Oct^3$ can be obtained in a similar way, by applying a
straightforward set of transformations to a well-chosen fiducial vector
\cite[Section~6.6]{Sta21}. Our construction shows that they can. One point of $\OP$ plays
the role of the fiducial vector, and the transformations are the $27$ additive characters
of $\GF(27)$, which form the group $(\mathbb{Z}/3)^3$.

The $39$ points of our warm-up example have a counterpart in quantum information theory as
well. They form $13$ triples of mutually orthogonal points, and two points in different
triples have inner product $\tfrac13$, so they are an octonionic analogue of mutually
unbiased bases \cite{WF89}. Finite geometry links the two structures in both settings. In
$\C^3$, the nine vectors of the Hesse SIC and the twelve vectors of four mutually unbiased
bases correspond to the points and lines of the affine plane $\AG(2,3)$
\cite[Section~3.2]{Sta21}. In $\OP$, our $27$ points correspond to the points of
$\AG(3,3)$, and our $39$ points come in $13$ triples, one for each line of $\AG(3,3)$ through $0$.

\section{Coloured lines in a finite field}
\label{sec:lines}

We begin with the finite field of $27$ elements, $\GF(27)$, and develop some properties that will prove useful in our construction of the Albert algebra and a tight $2$-design.

\subsection*{The field}
Write $\GF(27) = \GF(3)[Z]$ with $Z^3 = Z - 1$. This is the convention of the computer algebra
system GAP \cite{GAP}, where $Z$ is entered as \texttt{Z(27)}, so readers can follow the
computations below in GAP if they wish. We can write each element in the form 
$x = a + bZ + cZ^2$ with $a, b, c \in \GF(3)$. We write $a(x)$, $b(x)$, $c(x)$ for
its coordinates. Three facts are used below.
\begin{itemize}
\item \emph{Squares.} The non-zero elements of a finite field form a    cyclic group under multiplication. Since there are $26$ non-zero elements, the map $x \mapsto x^{13}$ sends the squares to $1$ and the non-squares to $-1$.
  Since $(-1)^{13} = -1$, the element $-1$ is a non-square, and each pair $\pm x$ with
  $x \neq 0$ contains exactly one square. The element $Z$ generates the group, so the squares are
  the even powers of $Z$.
\item \emph{Cubing.} Since $\GF(27)$ has characteristic $3$, the map $x \mapsto x^3$ is a
  field automorphism (the Frobenius automorphism) and its fixed field is $\GF(3)$. With $Z^3 = Z - 1$ this gives
  $x^3 = (a - b + c) + (b + c)Z + cZ^2$. In particular $b(x^3) = b(x) + c(x)$.
\item \emph{Orthogonality.} If $y \neq 0$, then $x \mapsto b(yx)$ is a nonzero linear map
  from $\GF(27)$ to $\GF(3)$, so it takes each value $9$ times. Hence
  \[
    \sum_{x \in \GF(27)} \omega^{b(yx)} = 9(1 + \omega + \omega^2) = 0 .
  \]
  For $y = 0$ the sum is $27$.
\end{itemize}

\subsection*{The lines}
As a vector space over $\GF(3)$, the field $\GF(27)$ has dimension $3$. Its elements are
therefore the points of the affine space $\AG(3,3)$. The \define{line} through $x$ with
\define{direction} $d \neq 0$ is the set $\{x, x + d, x - d\}$. Its three points add up to $3x = 0$.
Conversely, any three distinct elements with $x + y + z = 0$ form a line: if $y = x + d$,
then $z = -x - y = x - d$. So the lines of $\AG(3,3)$ are exactly the sets of three distinct
elements that add up to $0$. There are $117$ lines, each containing $3$ points, and each point lies on $13$ lines. 
Two distinct points $x, y$ lie on exactly one line, and its third point is $-x - y$.

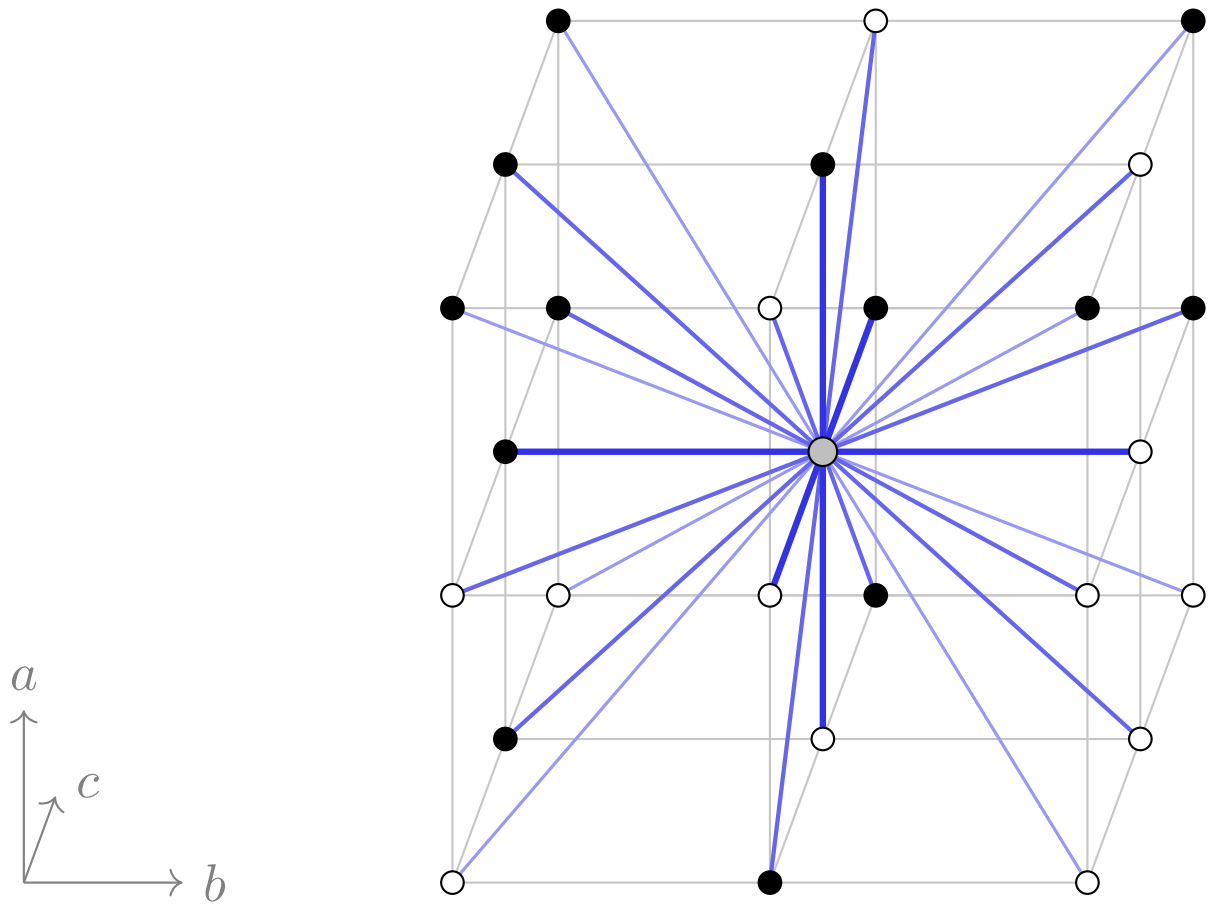
\begin{figure}[ht]
\centering
\begin{tikzpicture}[
    x={(0cm,1.9cm)}, y={(2.1cm,0cm)}, z={(0.35cm,0.95cm)},
    cube/.style={gray!45, thin},
    lineA/.style={very thick, darkblue},
    lineB/.style={thick, darkblue!75},
    lineC/.style={semithick, darkblue!50},
    sq/.style={circle, draw=black, fill=black, inner sep=1.5pt},
    nsq/.style={circle, draw=black, fill=white, inner sep=1.5pt},
    lab/.style={font=\small}
  ]
  \foreach \s in {-1, 0, 1} \foreach \t in {-1, 0, 1} {
    \draw[cube] (-1,\s,\t) -- (1,\s,\t);
    \draw[cube] (\s,-1,\t) -- (\s,1,\t);
    \draw[cube] (\s,\t,-1) -- (\s,\t,1);
  }
  \foreach \aa/\bb/\cc in {1/-1/-1, 1/-1/1, 1/1/-1, 1/1/1}
    \draw[lineC] ({-1*\aa},{-1*\bb},{-1*\cc}) -- (\aa,\bb,\cc);
  \foreach \aa/\bb/\cc in {-1/0/-1, -1/0/1, -1/-1/0, 0/-1/1, 0/1/1, 1/-1/0}
    \draw[lineB] ({-1*\aa},{-1*\bb},{-1*\cc}) -- (\aa,\bb,\cc);
  \foreach \aa/\bb/\cc in {0/0/1, 0/-1/0, 1/0/0}
    \draw[lineA] ({-1*\aa},{-1*\bb},{-1*\cc}) -- (\aa,\bb,\cc);
  \foreach \aa/\bb/\cc in {0/0/1, 0/-1/0, 1/0/0, -1/0/-1, -1/0/1, -1/-1/0, 0/-1/1,
      0/1/1, 1/-1/0, 1/-1/-1, 1/-1/1, 1/1/-1, 1/1/1} {
    \node[sq]  at (\aa,\bb,\cc) {};
    \node[nsq] at ({-1*\aa},{-1*\bb},{-1*\cc}) {};
  }
  \node[circle, draw=black, fill=gray!50, inner sep=1.9pt] at (0,0,0) {};
  \begin{scope}[shift={(-1,-2.35,-1)}]
    \draw[->, gray, thin] (0,0,0) -- (0,0.5,0) node[right, lab] {$b$};
    \draw[->, gray, thin] (0,0,0) -- (0,0,0.6) node[right, lab, yshift=2pt] {$c$};
    \draw[->, gray, thin] (0,0,0) -- (0.6,0,0) node[above, lab] {$a$};
  \end{scope}
\end{tikzpicture}
\caption{The $13$ lines through $0$ in $\AG(3,3)$, with the coordinates $a, b, c$ taken as
  $-1, 0, 1$ and the origin at the centre. On each line,
  one of the two nonzero points is a square (filled) and the other is a non-square (open).}
\label{fig:origin}
\end{figure}

\subsection*{The colours}
Of the two directions $\pm d$ of a line $L$, let $d$ be the one that is a square.
Define the \define{colour} of $L$ by
\[
  \varphi(L) = \omega^{\,b(x/d)}, \qquad x \in L .
\]
This does not depend on the choice of $x \in L$: replacing $x$ by $x \pm d$ changes $x/d$ by
$\pm 1$, and $b(x/d \pm 1) = b(x/d)$ because $b$ is linear and $b(1) = 0$.

The rule is easy to picture for the nine lines with direction $1$, shown in
Figure~\ref{fig:grid}. On such a line
only the coordinate $a(x)$ varies, so for each $j, k \in \GF(3)$ there is one line
\[
  L_{j,k} = \{\, x \in \GF(27) : b(x) = j,\ c(x) = k \,\}, \qquad
  \varphi(L_{j,k}) = \omega^{j} .
\]
The nine choices of $(j,k)$ form a $3 \times 3$ grid, coloured by its columns.
Multiplication by the $13$ nonzero squares carries direction $1$ to
each of the $13$ directions exactly once, and it preserves colours. So the lines in every
other direction are coloured in the same way.

\begin{figure}[ht]
\centering
\begin{tikzpicture}[
    scale=1.0,
    pt/.style={circle, fill=black, inner sep=1.2pt},
    colA/.style={very thick, darkblue},
    colB/.style={very thick, darkorange, dashed},
    colC/.style={very thick, darkgreen, densely dotted},
    ax/.style={->, gray, thin},
    lab/.style={font=\small}
  ]
  \foreach \bb/\sty in {0/colA, 1/colB, 2/colC} {
    \foreach \cc in {2, 1, 0} {
      \draw[\sty] ({1.5*\bb + 0.42*\cc}, {0.36*\cc}) -- ++(0, 2.4);
      \foreach \aa in {0, 1, 2}
        \node[pt] at ({1.5*\bb + 0.42*\cc}, {0.36*\cc + 1.2*\aa}) {};
    }
  }
  \draw[ax] (-1.5, -0.3) -- ++(1.0, 0) node[right, lab] {$b$};
  \draw[ax] (-1.5, -0.3) -- ++(0.49, 0.42) node[right, lab, yshift=2pt] {$c$};
  \draw[ax] (-1.5, -0.3) -- ++(0, 1.0) node[above, lab] {$a$};
  \begin{scope}[shift={(6.4, 0.35)}]
    \foreach \bb/\col/\name/\hd in
        {0/darkblue/1/{b = 0}, 1/darkorange/\omega/{b = 1}, 2/darkgreen/\omega^2/{b = -1}} {
      \foreach \cc in {0, 1, 2} {
        \draw[fill=\col!18] ({1.3*\bb}, {0.8*(2 - \cc)}) rectangle ++(1.3, 0.8);
        \node at ({1.3*\bb + 0.65}, {0.8*(2 - \cc) + 0.4}) {$\name$};
      }
      \node[lab] at ({1.3*\bb + 0.65}, 2.68) {$\hd$};
    }
    \foreach \cc/\hd in {0/{c = 0}, 1/{c = 1}, 2/{c = -1}}
      \node[lab, left] at (-0.05, {0.8*(2 - \cc) + 0.4}) {$\hd$};
  \end{scope}
\end{tikzpicture}
\caption{The nine lines of direction $1$ in $\AG(3,3)$, drawn as vertical lines
  (left), and their colours (right). The colour of $L_{j,k}$ is $\omega^{j}$.}
\label{fig:grid}
\end{figure}

Three properties follow directly from the definition of line colouring $\varphi$. Let $d$ be the square
direction of $L$, and let $x \in L$.
\begin{itemize}
\item The $13$ lines through $0$ have colour $1$. For such a line we may take $x = 0$, and
  $b(0) = 0$.
\item If $s$ is a nonzero square, then $\varphi(sL) = \varphi(L)$. The line $sL$ contains $sx$
  and has square direction $sd$, and $sx/(sd) = x/d$.
\item The colour $\varphi(-L)$ is the complex conjugate of $\varphi(L)$. The line $-L$ contains
  $-x$ and has the same square direction $d$, and $b(-x/d) = -b(x/d)$.
\end{itemize}

\subsection*{A formula for either direction}
The definition of the colour $\varphi(L)$ asks us to choose which of the two directions
$\pm d$ is square. The choice matters, because replacing $d$ by $-d$ changes the sign of
$x/d$ and turns the colour $\varphi(L)$ into its complex conjugate. We can rewrite the formula so that $d$
and $-d$ give the same colour. If $d$ is a square, then $d^{13} = 1$ and $d^{12} = 1/d$. If $d$
is not a square, then $d^{13} = -1$ and $d^{12} = 1/(-d)$, where $-d$ is the square direction.
So in both cases
\begin{equation}
  \varphi(L) = \omega^{\,b(x\,d^{12})}, \qquad x \in L,
  \label{eq:colour}
\end{equation}
where $d$ is either direction of $L$.

The exponent is linear in $x$. It is quadratic in $d$, because $d^{12} = d^3 \cdot d^9$ and
the maps $d \mapsto d^3$ and $d \mapsto d^9$ are linear over $\GF(3)$. We use this in
Section~\ref{sec:form-def} to find symmetries of the coloured lines.

We can also write $\varphi$ using the trace $\operatorname{Tr}(x) = x + x^3 + x^9$, which is a
linear map from $\GF(27)$ to $\GF(3)$, in place of the coordinate $b$. We have
$\operatorname{Tr}(1) = \operatorname{Tr}(Z) = 0$ and $\operatorname{Tr}(Z^2) = -1$. Since
$Z^3 = Z - 1$, this gives $b(x) = -\operatorname{Tr}(Zx)$, and \eqref{eq:colour} becomes
\[
  \varphi(L) = \omega^{-\operatorname{Tr}(Z x d^{12})} .
\]

\begin{remark}
In GAP, the following function returns the colour of the line through $x$ with direction $d$.
Here \texttt{E(3)} is $\omega$, and \texttt{IntFFE} turns an element of $\GF(3)$ into an integer.
\begin{lstlisting}
colour := function(x, d)
  return E(3)^(-IntFFE(Trace(GF(27), Z(27)*x*d^12)));
end;
\end{lstlisting}
\end{remark}

\section{A symmetric trilinear form and the Albert algebra}
\label{sec:form}

We now use the points of $\GF(27)$ and the colouring $\varphi$ of its lines to define a symmetric
trilinear form on a vector space of dimension $27$. With a choice of identity element, the
form defines a product, and a real subspace of dimension $27$ is closed under that product. That subspace is
the Albert algebra $\Herm(3,\Oct)$, whose primitive idempotents form the Cayley plane $\OP$.

\subsection{A symmetric trilinear form}
\label{sec:form-def}

Let $V$ be a complex vector space with basis $e_x$, $x \in \GF(27)$. Define a
symmetric trilinear form on $V$ by
\[
  \ip{e_x, e_y, e_z} =
  \begin{cases}
    1 & \text{if } x = y = z, \\
    -\tfrac12\, \varphi(L) & \text{if } L = \{x, y, z\} \text{ is a line}, \\
    0 & \text{otherwise.}
  \end{cases}
\]
So the form assigns the number $1$ to each of the $27$ points and the number
$-\tfrac12\varphi(L)$ to each of the $117$ lines. It is $0$ on all other triples of basis
vectors. 
The form is symmetric, because its value depends only on the set $\{x, y, z\}$.
For
$p = \sum a_x e_x$ it gives the cubic form
\begin{equation}
  \ip{p, p, p} = \sum_{x} a_x^3 \;-\; 3 \sum_{L = \{x,y,z\}} \varphi(L)\, a_x a_y a_z .
  \label{eq:cubic}
\end{equation}
Likewise, the symmetric trilinear form is determined by the cubic form.

Three families of symmetries come from the field. In each case $v \in \GF(27)$, and
$s$ is a nonzero square.
\begin{itemize}
\item \textbf{Characters.} Let $g_v(e_x) = \omega^{b(vx)} e_x$. This preserves the
  form because $b(vx) + b(vy) + b(vz) = 0$ when $x + y + z = 0$.
\item \textbf{Squares.} Let $\sigma_s(e_x) = e_{sx}$. Multiplication by $s$ permutes the
  points of $\AG(3,3)$. It sends a line $L = \{x, y, z\}$ to the line
  $sL = \{sx, sy, sz\}$, which has the same colour, because $\varphi(sL) = \varphi(L)$. So
  $\sigma_s$ preserves the form.
\item \textbf{Translations.} Let $\tau_v(e_x) = \lambda_x\, e_{x+v}$, where
  $\lambda_x = \omega^{b(vx^{12})}$. Translation by $v$ can change the colour of a line, and
  the scalars $\lambda_x$ compensate for this.
\end{itemize}

\begin{remark}
\label{rem:translations}
The translations show that no point of $\AG(3,3)$ plays a special role in this construction, and in
particular that $0$ does not. We do not use them later, but we include the proof that $\tau_v$
preserves the form. The form is linear in each entry, so
\[
  \ip{\tau_v(e_x), \tau_v(e_y), \tau_v(e_z)}
    = \lambda_x \lambda_y \lambda_z\, \ip{e_{x+v}, e_{y+v}, e_{z+v}} .
\]
We must show that this equals $\ip{e_x, e_y, e_z}$. If $x = y = z$, then both are $1$, because
$\lambda_x^3 = 1$. If $x, y, z$ are neither equal nor the points of a line, then both are $0$.

There remains the case where $L = \{x, y, z\}$ is a line. Let $d$ be a direction of $L$, with
$y = x + d$ and $z = x - d$. Then $L + v$ is a line with the same direction, and
\eqref{eq:colour} gives
\[
  \varphi(L + v) = \omega^{b((x + v)d^{12})} = \omega^{b(vd^{12})}\, \varphi(L) .
\]
So translation by $v$ multiplies the colour by $\omega^{b(vd^{12})}$, and we must show that
$\lambda_x \lambda_y \lambda_z$ cancels this factor. Since $x^{12} = x^3 \cdot x^9$ and cubing is
an automorphism,
\[
  (x \pm d)^{12} = (x^3 \pm d^3)(x^9 \pm d^9)
    = x^{12} \pm (x^3 d^9 + x^9 d^3) + d^{12} ,
\]
and so $x^{12} + y^{12} + z^{12} = 3x^{12} + 2d^{12} = -d^{12}$. Since $b$ is linear, the three
scalars multiply to
\[
  \lambda_x \lambda_y \lambda_z
    = \omega^{b(vx^{12}) + b(vy^{12}) + b(vz^{12})}
    = \omega^{b(v(x^{12} + y^{12} + z^{12}))}
    = \omega^{-b(vd^{12})} .
\]
The two factors cancel, and
\[
  \lambda_x \lambda_y \lambda_z\, \varphi(L + v)
    = \omega^{-b(vd^{12})}\, \omega^{b(vd^{12})}\, \varphi(L) = \varphi(L) .
\]
Multiplying both sides by $-\tfrac12$ gives
$\ip{\tau_v(e_x), \tau_v(e_y), \tau_v(e_z)} = \ip{e_x, e_y, e_z}$.
\end{remark}

\subsection{Choosing an identity}
\label{sec:identity}

The translations $\tau_v$ permute the $27$ basis vectors transitively, up to scalars, so no
basis vector $e_x$ is special. We choose $e_0$ as the identity for the algebra that we will
construct from the symmetric trilinear form, since $x = 0$ is the origin of $\AG(3,3)$. Since
$\ip{e_0, e_0, e_0} = 1$, we can use the general construction described in
\cite[II.4.2]{McC04} (see also \cite[(5.14)]{SV00}). This construction defines a trace
$\tr(p)$, inner product $\ip{p,q}$ and a commutative product $p\circ q$ by
\begin{equation}
\begin{aligned}
  \tr(p) &= 3\ip{p, e_0, e_0}, \\
  \ip{p,q} &= \tr(p)\tr(q) - 6\ip{p, q, e_0}, \\
  \ip{p \circ q, r} &= 3\ip{p,q,r} + \tfrac12\bigl(\tr(p)\,\ip{q,r} + \tr(q)\,\ip{p,r} \\
     &\qquad\qquad\qquad\quad {} + \tr(r)\,\ip{p,q} - \tr(p)\tr(q)\tr(r)\bigr).
\end{aligned}
\label{eq:product}
\end{equation}
The bilinear form is nondegenerate, as Remark~\ref{rem:hyperbolic} shows, so the last line
defines $p \circ q$.

Written out in terms of the trilinear form alone, these are
\begin{equation}
\begin{aligned}
  \tr(p) &= 3\ip{p, e_0, e_0}, \\
  \ip{p,q} &= 9\ip{p, e_0, e_0}\ip{q, e_0, e_0} - 6\ip{p, q, e_0}, \\
  \ip{p \circ q, r} &= 3\ip{p,q,r} + 27\ip{p, e_0, e_0}\ip{q, e_0, e_0}\ip{r, e_0, e_0} \\
     &\qquad {} - 9\bigl(\ip{p, e_0, e_0}\ip{q, r, e_0} + \ip{q, e_0, e_0}\ip{p, r, e_0}
       + \ip{r, e_0, e_0}\ip{p, q, e_0}\bigr).
\end{aligned}
\label{eq:productform}
\end{equation}
Only the form and $e_0$ appear on the right. So every linear map that preserves the form and
fixes $e_0$ is an automorphism of the algebra. In particular, this holds for the maps $g_v$
and $\sigma_s$. The last expression is also symmetric in $p, q, r$, so
$\ip{p \circ q, r} = \ip{p, q \circ r}$.

\begin{remark}
\label{rem:hyperbolic}
The lines through $0$ have colour $1$, so $\tr(p)$ returns $3$ times the coefficient of $e_0$ and $\ip{e_x, e_y} = 3$ if
$x + y = 0$ and $0$ otherwise. 
Thus $V$ is the orthogonal sum of the line through $e_0$ and the $13$ hyperbolic planes
spanned by the pairs $e_x, e_{-x}$ with $x \neq 0$.
\end{remark}

\begin{remark}
Evaluating the last line of \eqref{eq:product} on basis vectors gives
the structure constants: $e_0$ is the identity, and for $x, y \neq 0$
\begin{equation}
  e_x \circ e_x = e_{-x}, \qquad
  e_x \circ e_{-x} = e_0, \qquad
  e_x \circ e_y = -\tfrac12\, \varphi(L)\, e_{x+y} \quad (x \neq \pm y),
  \label{eq:constants}
\end{equation}
where $L$ is the line through $x$ and $y$. Putting
$r = e_0$ in \eqref{eq:product} gives $\ip{p, q} = \tr(p \circ q)$.
\end{remark}

\subsection{The real form}
\label{sec:real}

The conjugate-linear map $e_x \mapsto e_{-x}$ fixes $e_0$ and carries the form to its
complex conjugate, because $\varphi(-L)$ is the conjugate of $\varphi(L)$. On the real
space of its fixed points,
\[
  J = \Bigl\{ \sum_x a_x e_x \;:\; a_{-x} = \conj{a_x} \Bigr\}, \qquad \dim_{\R} J = 27,
\]
the form is therefore real-valued, and $J$ is a real algebra with identity $e_0$. For
$p = \sum a_x e_x$ and $q = \sum b_x e_x$ in $J$ we have
\begin{equation}
  \ip{p,q} = 3 \sum_{x} a_x\, \conj{b_x} ,
  \label{eq:traceform}
\end{equation}
which is positive definite. The maps $g_v$ and $\sigma_s$ preserve $J$. Let $\Gamma$ be the group of automorphisms of $J$ that they generate.

\subsection{The Albert algebra}
\label{sec:albert}

We now identify $J$ as the Albert algebra.

\begin{theorem}
\label{thm:albert}
The algebra $J$ is isomorphic to the Albert algebra $\Herm(3,\Oct)$ of hermitian $3 \times 3$
matrices over the octonions, with the symmetrised matrix product. The isomorphism carries $e_0$
to the identity matrix, $\tr$ to the trace, and $\ip{p,p,p}$ to the determinant.
\end{theorem}

We prove this in Appendix~\ref{sec:explicit}, where we give the isomorphism explicitly in terms of
complex $3 \times 3$ matrices. The idea is simple. The formulas \eqref{eq:product} also recover the
trace and the product of $\Herm(3,\Oct)$ from its determinant and the identity matrix. So it is enough
to find a linear map that carries $e_0$ to the identity matrix and the cubic form \eqref{eq:cubic} to
the determinant. It follows that $J$ is the real Albert algebra, and that $V$ is its complexification,
the split Albert algebra.

\section{Points and 2-designs in the Cayley plane}
\label{sec:designs}
We now describe the points of $\OP$ by quadratic equations, and give a test for $2$-designs.
We then solve the equations twice. The first solutions give a $2$-design of $39$ points, which
form $13$ mutually unbiased bases. Cohn, Kumar and Minton constructed $39$ points with the same
inner products in octonion coordinates \cite[Theorem~8.3]{CKM16}. The reader may verify that our set is not isometric to
theirs (compare $\ip{p,q,r}$ on triples of distinct points for each design). Ours has one
orthogonal triple of points for each line of $\AG(3,3)$ through $0$, and it is a single orbit of
the symmetry group $\Gamma$. The second solution gives a tight $2$-design of $27$ points with all
pairwise inner products equal to $4/13$. We find one point $p$ whose coefficients are spread
evenly over all $13$ lines through $0$, and which is fixed by the automorphisms $\sigma_s$, where
$s$ is a nonzero square of $\GF(27)$. The other $26$ points are the images $g_v(p)$ under the
characters $g_v$ with $v \neq 0$. So this design is also a single orbit of $\Gamma$, and its
points correspond to the points of $\AG(3,3)$.

\subsection{Constructing Cayley plane points}
\label{sec:points}

The points of the Cayley plane $\OP$ are the idempotents of trace $1$ in
$J \cong \Herm(3,\Oct)$, and the inner product of two points $p, q$ is $\ip{p, q}$. The
trilinear form describes them directly. The following criterion is a special case of
\cite[Theorem~5.5.1]{SV00}, where the condition is written $p \times p = 0$. We include a short proof in our notation.

\begin{lemma}
\label{lem:points}
An element $p \in J$ with $\tr(p) = 1$ is a point of $\OP$ if and only if
$\ip{p, p, q} = 0$ for all $q$.
\end{lemma}

\begin{proof}
If $\tr(p) = 1$, then \eqref{eq:product} gives
\[
  \ip{p \circ p - p,\ q} = 3\ip{p,p,q} + \tfrac12\tr(q)\bigl(\ip{p,p} - 1\bigr) .
\]
If $\ip{p, p, q} = 0$ for all $q$, then $\ip{p, p} = 1 - 6\ip{p, p, e_0} = 1$, so the right
side is $0$ and $p \circ p = p$. Conversely, if $p \circ p = p$, then
$\ip{p, p} = \tr(p \circ p) = 1$, and so $\ip{p, p, q} = 0$.
\end{proof}
We now turn this criterion into equations for the coefficients of $p$. Let $p = \sum a_x e_x$ be
an element of $J$ with trace $1$, that is, with $a_0 = \tfrac13$. We want to know which values of
the $a_x$ make $p$ idempotent, and so a point of $\OP$. By Lemma~\ref{lem:points}, this happens
when $\ip{p, p, q} = 0$ for all $q$. This condition is linear in $q$, so it is enough to check it
for the basis vectors $q = e_y$. Expanding $\ip{p, p, e_y} = 0$ shows that $p$ is a point exactly
when
\begin{equation}
  a_y^2 = \sum_{L = \{y, x, x'\}} \varphi(L)\, a_x a_{x'}
  \qquad \text{for every } y \in \GF(27),
  \label{eq:points}
\end{equation}
where the sum runs over the $13$ lines through $y$. There is one equation for each point
$y$ of $\AG(3,3)$. The equations at $y$ and $-y$ are complex conjugates of each other.

\subsection{Testing for 2-designs}
\label{sec:test}

We now describe a simple test for whether a design $X \subset \OP$ has strength $2$, that is,
whether it is a $2$-design. The test uses only the inner products between the points of $X$. It
is due to Hoggar \cite{Hog82}, and we follow the notation of \cite[Section~4.2]{Nas23}. Put
\[
  Q_0(\alpha) = 1, \qquad
  Q_1(\alpha) = 13(3\alpha - 1), \qquad
  Q_2(\alpha) = 9(91\alpha^2 - 65\alpha + 10) .
\]
These are the renormalised Jacobi polynomials of $\OP$ of degree at most $2$. The set $X$ is a
$t$-design exactly when
\begin{equation}
  \sum_{p \in X} \sum_{q \in X} Q_k(\ip{p, q}) = 0 \qquad \text{for } k = 1, \dots, t .
  \label{eq:test}
\end{equation}
Let $A$ be the angle set of $X$. The \define{annihilator polynomial} of $X$ is
\[
  \operatorname{ann}(\alpha) = |X| \prod_{\beta \in A} \frac{\alpha - \beta}{1 - \beta} ,
\]
so that $\operatorname{ann}(1) = |X|$ and $\operatorname{ann}(\beta) = 0$ for all $\beta \in A$.
A $2$-design is tight when it has one angle and
$\operatorname{ann}(\alpha) = Q_0(\alpha) + Q_1(\alpha) = 39\alpha - 12$. Such a design has
$\operatorname{ann}(1) = 27$ points, and its angle is the root $\tfrac4{13}$.

\begin{lemma}
\label{lem:designs}
Let $X$ be a finite set of points of $\OP$.
\begin{enumerate}
\item If $X$ consists of $39$ points in $13$ orthogonal triples, and points in different triples
  have inner product $\tfrac13$, then $X$ is a $2$-design.
\item If $X$ consists of $27$ points, and each pair has inner product $\tfrac4{13}$, then $X$
  is a tight $2$-design.
\end{enumerate}
\end{lemma}

\begin{proof}
(1) Each point of $X$ has inner product $1$ with itself, $0$ with $2$ points, and $\tfrac13$ with the
other $36$. We have
\begin{align*}
  Q_1(1) + 2\,Q_1(0) + 36\,Q_1\bigl(\tfrac13\bigr) &= 26 - 26 + 0 = 0, \\
  Q_2(1) + 2\,Q_2(0) + 36\,Q_2\bigl(\tfrac13\bigr) &= 324 + 180 - 504 = 0 .
\end{align*}
Summing over the points of $X$ gives \eqref{eq:test} for $t = 2$.

(2) Each point of $X$ has inner product $1$ with itself and $\tfrac4{13}$ with the other $26$. We have
\begin{align*}
  Q_1(1) + 26\,Q_1\bigl(\tfrac4{13}\bigr) &= 26 - 26 = 0, \\
  Q_2(1) + 26\,Q_2\bigl(\tfrac4{13}\bigr) &= 324 - 324 = 0 ,
\end{align*}
so $X$ is a $2$-design as before. Its annihilator polynomial is
$39\bigl(\alpha - \tfrac4{13}\bigr) = Q_0(\alpha) + Q_1(\alpha)$, so $X$ is tight.
\end{proof}

The sets in (1) are systems of mutually unbiased bases, and those in (2) are the octonionic analogue
of a SIC. The annihilator polynomial of a set as in (1) is
\[
  \operatorname{ann}(\alpha) = \tfrac{117}{2}\,\alpha\bigl(\alpha - \tfrac13\bigr)
    = Q_0(\alpha) + \tfrac47\, Q_1(\alpha) + \tfrac1{14}\, Q_2(\alpha) .
\]
Such a set has two angles, so it is not a tight $2$-design.

\subsection{A warm-up: one line at a time}
\label{sec:warmup}

We look for the simplest solutions of the equations \eqref{eq:points}, those with very few nonzero
coefficients. Let $d$ be a nonzero square, so that $\{0, d, -d\}$ is a line through $0$, and put
\[
  E_k(d) = \tfrac13\bigl(e_0 + \omega^k e_d + \omega^{-k} e_{-d}\bigr), \qquad k = 0, 1, 2 .
\]

\begin{lemma}
\label{lem:warmup}
Each $E_k(d)$ is a primitive idempotent of $J$, that is, a point of $\OP$.
\end{lemma}

\begin{proof}
The nonzero coefficients of $E_k(d)$ are $a_0 = \tfrac13$, $a_d = \tfrac13\omega^k$ and
$a_{-d} = \tfrac13\omega^{-k}$. Since $a_{-d} = \conj{a_d}$ and $a_0 = \tfrac13$, the element
$E_k(d)$ lies in $J$ and has trace $1$. So we must check the equation \eqref{eq:points} for each
$y \in \GF(27)$.

A line $\{y, x, x'\}$ contributes to the right side only if $a_x$ and $a_{x'}$ are both nonzero,
that is, if $x$ and $x'$ are two of the points $0, d, -d$. The only line through two of these points
is $\{0, d, -d\}$. If $y$ is not on this line, then no line contributes, and both sides are $0$. If
$y$ is on this line, then only this line contributes. Its colour is $1$, because it passes through
$0$. So the equations for $y = 0, d, -d$ are
\[
  a_0^2 = a_d\, a_{-d}, \qquad a_d^2 = a_0\, a_{-d}, \qquad a_{-d}^2 = a_0\, a_d ,
\]
and they hold because $\omega^3 = 1$.
\end{proof}

\begin{lemma}
\label{lem:frames}
For each nonzero square $d$, the points $E_0(d), E_1(d), E_2(d)$ form a Jordan frame of $J$. That
is, they are orthogonal primitive idempotents with sum $e_0$.
\end{lemma}

\begin{proof}
By \eqref{eq:constants} we have $e_d \circ e_d = e_{-d}$, $e_{-d} \circ e_{-d} = e_d$ and
$e_d \circ e_{-d} = e_0$. Multiplying out and collecting terms gives
\[
  E_k(d) \circ E_m(d) = \tfrac13\bigl(1 + \omega^{k-m} + \omega^{m-k}\bigr)\, E_m(d) ,
\]
which is $0$ for $k \neq m$. Since $1 + \omega + \omega^2 = 0$, the sum of the three points is $e_0$.
\end{proof}

There are $13$ nonzero squares $d$, one for each line through $0$. So we have $13$ Jordan frames,
with $39$ points of $\OP$ in all. Two points in the same frame have inner product
$\ip{E_k(d), E_m(d)} = \tr(E_k(d) \circ E_m(d)) = 0$. If $d \neq d'$, then $E_k(d)$ and $E_m(d')$
have only the basis vector $e_0$ in common, so \eqref{eq:traceform} gives
\[
  \ip{E_k(d), E_m(d')} = 3 \cdot \tfrac13 \cdot \tfrac13 = \tfrac13 .
\]
So the $39$ points are a system of $13$ mutually unbiased bases in $\OP$, in the sense of
\cite[Section~8.2]{CKM16}. By Lemma~\ref{lem:designs}, they form a $2$-design.

\subsection{All thirteen lines at once}
\label{sec:thirteen}

To find a tight design we do the opposite, and spread the point evenly over the $13$ lines
through $0$. We look for a point $p$ fixed by all the maps $\sigma_s$. It has one
coefficient on the squares and the conjugate coefficient on the non-squares:
\[
  p = \tfrac13\, e_0 + \sum_{x \text{ nonzero square}} \bigl( z\, e_x + \bar z\, e_{-x} \bigr).
\]

\begin{proposition}
\label{prop:point}
Let $z$ be one of the three cube roots of $(5 - 3\sqrtm)/9126$. Then $p$ is a point of
$\OP$, and $|z|^2 = 1/117$.
\end{proposition}

\begin{proof}
We have $1 - 3\omega = (5 - 3\sqrtm)/2$ and $|1 - 3\omega|^2 = 13$. So
$|z^3| = \sqrt{13}/4563$, which gives $|z|^2 = 1/117$. The trace of $p$ is $1$, so we check
the equations \eqref{eq:points}. Since $p$ is fixed by the maps $\sigma_s$, and the equations
at $y$ and $-y$ are conjugate, it is enough to take $y = 0$ and $y = -1$.

\emph{The equation at $y = 0$.} The $13$ lines through $0$ have colour $1$, and each
contributes $|z|^2$. The equation is $\tfrac19 = 13|z|^2$, which holds.

\emph{The lines through $-1$.} For each nonzero square $s$ take the square direction
$d = 1/s$. This gives the $13$ lines
\[
  L_s = \{-1,\ -1 + \tfrac1s,\ -1 - \tfrac1s\}, \qquad
  \varphi(L_s) = \omega^{b(-s)} = \omega^{-b(s)} .
\]
The line $L_1 = \{-1, 0, 1\}$ has colour $1$ and contributes $z/3$.

Cubing (the Frobenius automorphism) fixes $-1$ and carries $L_s$ to $L_{s^3}$. It permutes the other $12$ lines in four
cycles of three, because an element with $s^3 = s$ lies in $\GF(3)$. It also preserves
squares, so the product $a_x a_{x'}$ is the same for the three lines of a cycle. But it
changes the colours, since $b(s^3) = b(s) + c(s)$. If $c(s) \neq 0$, then the three colours
in the cycle are $1, \omega, \omega^2$, and the cycle contributes $0$.

Only the squares $s \neq 1$ with $c(s) = 0$ remain. The candidates are $\pm Z$,
$\pm(Z + 1)$ and $\pm(Z - 1)$. Here $Z^3 = Z - 1$ and $Z^9 = Z + 1$, and
$Z^{13} = Z(Z - 1)(Z + 1) = Z^3 - Z = -1$. So $Z$, $Z - 1$ and $Z + 1$ are non-squares, and their
negatives are squares. The squares $-Z$, $-(Z - 1)$ and $-(Z + 1)$ form a single cycle. They have
$b(s) = -1$, so the three lines have colour $\omega$. For $s = -Z$
the other two points of the line are $-(Z + 1)/Z$ and $-(Z - 1)/Z$, which are non-squares.
So each of these three lines contributes $\omega\, \bar z^2$, and together they contribute
$3\omega\, \bar z^2$.

\emph{The equation at $y = -1$.} The coefficient of $p$ at $-1$ is $\bar z$, so the equation
is
\[
  \bar z^{\,2} = \tfrac13\, z + 3\omega\, \bar z^{\,2}, \qquad \text{that is,} \qquad
  \tfrac13\, z = (1 - 3\omega)\, \bar z^{\,2} .
\]
Multiplying by $3z^2$ turns this into
$z^3 = 3(1 - 3\omega)|z|^4 = 3(1 - 3\omega)/117^2$, which is $(5 - 3\sqrtm)/9126$.
\end{proof}

\subsection{A tight 2-design}
\label{sec:tight}

\begin{theorem}
\label{thm:main}
Let $p$ be the point of Proposition~\ref{prop:point}. The $27$ points
\[
  P_v = g_v(p) = \tfrac13\, e_0 + \sum_{x \text{ nonzero square}}
    \bigl( z\, \omega^{b(vx)}\, e_x + \bar z\, \omega^{-b(vx)}\, e_{-x} \bigr),
  \qquad v \in \GF(27),
\]
have pairwise inner products $4/13$, and they form a tight $2$-design in $\OP$.
\end{theorem}

\begin{proof}
Each $g_v$ is an automorphism of $J$, so each $P_v$ is a point. The coefficient of $P_v$ at
$x$ is $\omega^{b(vx)} a_x$, where $a_x$ is the coefficient of $p$. All coefficients of $p$
other than $a_0$ have $|a_x|^2 = 1/117$. So for $u \neq v$, \eqref{eq:traceform} gives
\[
  \ip{P_u, P_v} = 3 \sum_x |a_x|^2\, \omega^{b((u-v)x)}
  = \tfrac13 + \tfrac{1}{39} \sum_{x \neq 0} \omega^{b((u-v)x)} .
\]
Since $u - v \neq 0$, orthogonality says that the sum of $\omega^{b((u-v)x)}$ over all
$x \in \GF(27)$ is $0$. The term at $x = 0$ is $1$, so the sum over $x \neq 0$ is $-1$, and
\[
  \ip{P_u, P_v} = \tfrac13 - \tfrac1{39} = \tfrac{4}{13} .
\]
In particular the $27$ points are distinct. By Lemma~\ref{lem:designs}, they form a tight $2$-design.
\end{proof}

The design inherits the geometry of the field $\GF(27)$. The map $g_u$ sends $P_v$ to
$P_{u+v}$. Since $\sigma_s$ fixes $p$, it sends $P_v$ to $P_{v/s}$. So the $27$ points are a copy of
$\AG(3,3)$, on which $\Gamma$ acts as the group of maps $v \mapsto sv + u$, with $s$ a nonzero
square. It has order $351$.

\section{Conclusion}
\label{sec:known}

We have constructed a tight $2$-design in the Cayley plane with exact coordinates. The
construction starts from the arithmetic of $\GF(27)$. Each of the $117$ lines of $\AG(3,3)$ has two opposite directions, and exactly one of them is a
square in the field. Choosing that direction gives each line one of three colours, the cube roots
of unity. The coloured lines define a symmetric trilinear form, and the form defines the Albert
algebra. In this model the design is the orbit of a single point under the additive
characters of $\GF(27)$, and its $27$ points are a copy of $\AG(3,3)$.

Parts of this picture were known. Griess \cite{Gri90} constructed the Albert algebra on a basis
indexed by an elementary abelian group of order $27$, with structure constants $1$ or $-\tfrac12$
times cube roots of unity.
The corresponding grading by $(\mathbb{Z}/3)^3$ is well studied, and it can be seen in a model built
from three copies of $\Mat(3,\C)$ \cite[Sections~2.4 and~3.4]{DM09}. As far as we know, the
colouring of the lines of $\GF(27)$, the resulting formula for the trilinear form, and this explicit
tight $2$-design are new.

\section*{Acknowledgement of the use of AI}

This paper is my first serious attempt to use an AI model as a research tool. I tried to
follow the spirit of \cite{MAI26}: to answer a question that had eluded me, in a way that
leads to better understanding. 
The paper was developed in extended conversations with Claude, an AI model made by
Anthropic: Claude Sonnet 5.5 for the first numerical search, and Claude Opus 5.5 from then on.
Claude contributed mathematics as well as
writing, and the process deserves a transparent description.

I asked Claude to find a tight $2$-design in $\OP$, something I sought to do (without success) during
my doctoral work \cite{Nas23}. Claude proposed looking for one as an orbit of a subgroup
$(\mathbb{Z}/3)^3$ of $\F$, found a first example by a numerical search, and identified exact
coordinates for it. I checked this example in GAP, but it was messy. I asked Claude to use
the $27$ points themselves as a basis of the Albert algebra, hoping for structure constants
in a number field of lower degree over the rationals, and to search for simpler examples in
these coordinates. Claude looked for a point fixed by an element of order $13$, and noticed
that this symmetry is multiplication by the nonzero squares of $\GF(27)$. I then asked whether
the Albert algebra has a basis indexed by $\GF(27)$ that would simplify the example. This,
after many refinements, led to the construction in this paper.

My task was to turn a correct but opaque example into one that can be explained. I asked for
the construction to be expressed in the arithmetic of $\GF(27)$ and the geometry of
$\AG(3,3)$, for the algebra to come from a symmetric trilinear form on the coloured lines, and
for an explicit map to the octonionic matrices. I recognised that the $13$ Jordan frames give
a $39$-point design, and placed it before the tight one. Claude wrote the first draft, produced the figures, and
supplied various proofs for me to choose between. I revised the text section by section, questioning arguments,
rewriting passages and rejecting several of Claude's proposals.

Claude made some mistakes in the exploratory work, which were caught by further questions
or computation. 
The results presented here do not rest on its authority. 
The proofs are written to be checked by hand. 
Claude tested the main identities in exact arithmetic, and I
ran some tests of my own in GAP. One statement, that our $39$ points are not isometric to those of
\cite{CKM16}, rests on a computer calculation by Claude and is not proved here (which a reader could easily repeat). Claude also
wrote a Lean proof, with the Mathlib library, that certifies the lemmas, propositions and
theorems of this paper. It takes the hermitian idempotents of trace $1$ as the points of
$\OP$, and it does not certify results quoted from the literature, such as the test
\eqref{eq:test}.
The choice of what to present is mine, and I take responsibility for the content of the paper,
including any errors that remain.

\appendix
\section{An explicit isomorphism}
\label{sec:explicit}

We prove Theorem~\ref{thm:albert} by constructing an isomorphism from $J$ to $\Herm(3,\Oct)$ by hand,
with complex $3 \times 3$ matrices.

\subsection{Octonionic matrices as pairs of complex matrices}
\label{sec:pairs}

The real Albert algebra $\Herm(3,\Oct)$ consists of the hermitian $3 \times 3$
matrices over the octonions $\Oct$, with the symmetrised matrix product. Its
determinant is the cubic form
\[
  \det \begin{pmatrix}
    \alpha_1 & o_3 & \conj{o_2} \\
    \conj{o_3} & \alpha_2 & o_1 \\
    o_2 & \conj{o_1} & \alpha_3
  \end{pmatrix}
  = \alpha_1\alpha_2\alpha_3 - \sum_i \alpha_i |o_i|^2
    + 2\re\bigl((o_1 o_2) o_3\bigr) .
\]
Freudenthal showed that the trace, the trace form and the product of $\Herm(3,\Oct)$
are recovered from the determinant and the identity matrix by the formulas
\eqref{eq:product}, where $\ip{p, p, p} = \det(p)$ \cite[II.4.2.2 and II.4.4.1]{McC04}. So it
is enough to match our form with this determinant.

Write an octonion as a complex number and a complex vector,
$(z, u) \in \C \oplus \C^3$, with
\[
  (z,u)(w,v) = \bigl(zw - u^* v,\ \bar z\, v + w\, u - \conj{u \times v}\,\bigr), \qquad
  \conj{(z,u)} = (\bar z, -u), \qquad
  u^* v = \sum_i \conj{u_i}\, v_i .
\]
Let $o_i = (z_i, u_i)$. We store the octonionic matrix as a pair of complex matrices: a
hermitian matrix $A$, and an arbitrary matrix $B$ whose rows are the three vectors
$u_i$.
\[
  A = \begin{pmatrix}
    \alpha_1 & z_3 & \bar z_2 \\
    \bar z_3 & \alpha_2 & z_1 \\
    z_2 & \bar z_1 & \alpha_3
  \end{pmatrix}, \qquad
  B = \begin{pmatrix} u_1 \\ u_2 \\ u_3 \end{pmatrix}.
\]
So $\Herm(3,\Oct) = \Herm(3,\C) \oplus \Mat(3,\C)$, with dimension $9 + 18 = 27$. This
decomposition is well known \cite[Section~4.2]{Dub16}.

\begin{lemma}
\label{lem:pairdet}
In these terms the octonionic determinant is
\[
  \det(A, B) = \det A + \det B + \det B^* - \tr(A B B^*) .
\]
\end{lemma}

\begin{proof}
We have $|o_i|^2 = |z_i|^2 + |u_i|^2$, and the terms without any $u_i$ add up to
$\det A$. Multiplying out $(o_1 o_2) o_3$ and taking real parts, the remaining terms are
\[
  -\sum_i \alpha_i |u_i|^2
  \;-\; 2\re\bigl(z_3\, u_1^* u_2 + z_1\, u_2^* u_3 + z_2\, u_3^* u_1\bigr)
  \;+\; 2\re\bigl((u_1 \times u_2)\cdot u_3\bigr) .
\]
The last term is $2\re(\det B) = \det B + \det B^*$. The others are $-\tr(ABB^*)$,
because the entry of $BB^*$ in row $j$ and column $i$ is $u_i^* u_j$.
\end{proof}

\subsection{Twenty-seven unitary matrices}
\label{sec:unitary}

We need a formula for the colours that fits these matrices. For $x, y \in \GF(27)$ put
\[
  q(x) = -a^2 b + b^2 c + c^2 a, \qquad [x,y] = b(x)c(y) - c(x)b(y) ,
\]
where $x = a + bZ + cZ^2$. The function $q$ is odd, and $[x,y]$ is bilinear and alternating.

\begin{lemma}
\label{lem:phase}
Let $L$ be a line with direction $d$, and let $x$ be a point of $L$. Then
\[
  \varphi(L) = \omega^{\,\sum_{y \in L} q(y) \,+\, a(d)\,[x,d]} .
\]
\end{lemma}

\begin{proof}
Let $d = \alpha + \beta Z + \gamma Z^2$. If we expand $q(x + td)$ in powers of
$t \in \GF(3)$ and sum over $t$, only the coefficient of $t^2$ survives, with the factor
$2 = -1$. This gives
\[
  \sum_{y \in L} q(y) = -a(\gamma^2 + \alpha\beta) + b(\alpha^2 + \beta\gamma) - c(\beta^2 - \alpha\gamma) .
\]
Multiplying $d^3$ and $d^9$ gives
\[
  d^{12} = (\alpha^2 - \beta^2 + \gamma^2 - \alpha\gamma + \beta\gamma)
         - (\gamma^2 + \alpha\beta)\,Z
         + (\beta^2 - \gamma^2 - \alpha\gamma)\,Z^2 .
\]
Multiplying by $x$ and taking the coordinate $b$ gives
$b(x\,d^{12}) = \sum_{y \in L} q(y) + \alpha\,[x,d]$. Now use \eqref{eq:colour}.
\end{proof}

Write $\Id$ for the $3 \times 3$ identity matrix. Choose unitary $3 \times 3$ matrices $R$ and
$T$ with $R^3 = T^3 = \Id$ and $TR = \omega RT$, for example a cyclic permutation matrix and a
diagonal matrix of cube roots of unity. For $x = a + bZ + cZ^2$ put
\[
  W_x = \omega^{q(x) - bc}\, R^b T^c .
\]
A direct check gives
\begin{equation}
  W_x W_y = \omega^{q(x) + q(y) - q(x+y) + [x,y]}\, W_{x+y} .
  \label{eq:weyl}
\end{equation}
The three points $x \in \GF(3)$ have $W_x = \Id$. Since $q$ is odd, \eqref{eq:weyl} gives
$W_x W_{-x} = \Id$, so $W_{-x} = W_x^*$. If $(b, c) \neq (0, 0)$, then $W_x^3 = \Id$, and $W_x$ has
trace $0$, because conjugation by $R$ or $T$ multiplies it by a cube root of unity other than $1$.
So its eigenvalues are $1, \omega, \omega^2$. In particular every $W_x$ has determinant $1$.

The coordinate $a$ divides $\AG(3,3)$ into the three parallel planes
\[
  P_k = \{\, x \in \GF(27) : a(x) = k \,\}, \qquad k = 0, 1, -1 .
\]
A line either lies in one of these planes or meets each of them once. Each plane contains exactly
one point of $\GF(3)$, and distinct points of a plane have distinct coordinates $(b, c)$. So, by
\eqref{eq:weyl}, $\tr(W_x^* W_y) = 0$ for distinct $x, y$ in the same plane.

\begin{lemma}
\label{lem:planes}
For each $k$ and any complex numbers $m_x$,
\[
  \det\Bigl( \sum_{x \in P_k} m_x W_x \Bigr)
  = \sum_{x \in P_k} m_x^3 \;-\; 3 \sum_{L = \{x,y,z\} \subset P_k} \varphi(L)\, m_x m_y m_z .
\]
\end{lemma}

\begin{proof}
By \eqref{eq:weyl}, conjugation by $W_v$ multiplies $W_x$ by $\omega^{2[v,x]}$, and it preserves
the determinant. So a monomial $m_x m_y m_z$ can occur only if the $(b, c)$-coordinates of
$x, y, z$ have sum $0$, which means that $x = y = z$ or $\{x, y, z\}$ is a line of $P_k$. The
monomials $m_x^3$ have coefficient $\det W_x = 1$. Let $L = \{x, y, z\}$ be a line of $P_k$. Its
directions have $a(d) = 0$, so Lemma~\ref{lem:phase} gives $\varphi(L) = \omega^{q(x) + q(y) + q(z)}$,
and \eqref{eq:weyl} gives
\[
  W_x W_y W_z = \omega^{q(x) + q(y) + q(z) + [x,y]}\, \Id = \varphi(L)\, \omega^{[x,y]}\, \Id .
\]
There are two cases.
\begin{itemize}
\item \emph{The line contains the point $x \in \GF(3)$.} Then $W_x = \Id$, $[x, y] = 0$, and
  $W_z = \varphi(L) W_y^{-1}$. If $\lambda$ runs over the eigenvalues $1, \omega, \omega^2$ of $W_y$,
  the determinant of $m_x \Id + m_y W_y + m_z W_z$ is the product of the three numbers
  $m_x + \lambda m_y + \varphi(L)\lambda^{-1} m_z$, which is
  $m_x^3 + m_y^3 + m_z^3 - 3\varphi(L)\, m_x m_y m_z$.
\item \emph{The line does not contain such a point.} Then $W_x, W_y, W_z$ and their products in
  pairs have trace $0$. The determinant of a $3 \times 3$ matrix $M$ is $\tfrac13 \tr(M^3)$ plus
  terms containing $\tr(M)$, so the coefficient is $\tfrac13$ times the sum of the traces of the
  six products of $W_x, W_y, W_z$. With $k = [x, y] \neq 0$, three of these products are
  $\varphi(L)\omega^k \Id$ and three are $\varphi(L)\omega^{-k} \Id$. So the coefficient is
  $3(\omega + \omega^2)\varphi(L) = -3\varphi(L)$. \qedhere
\end{itemize}
\end{proof}

\subsection{The isomorphism}
\label{sec:iso}

\begin{theorem}
\label{thm:iso}
Let $R$ and $T$ be unitary $3 \times 3$ matrices with $R^3 = T^3 = \Id$ and $TR = \omega RT$. For
$x = a + bZ + cZ^2$ in $\GF(27)$ put
\[
  W_x = \omega^{q(x) - bc}\, R^b T^c, \qquad q(x) = -a^2 b + b^2 c + c^2 a ,
\]
and let $P_k$ be the plane $a(x) = k$. For $p = \sum a_x e_x \in J$ put
\[
  A = \sum_{x \in P_0} a_x W_x, \qquad B = \sum_{x \in P_1} a_x W_x .
\]
Then $p \mapsto (A, B)$ is an isomorphism of algebras from $J$ onto $\Herm(3,\Oct)$, and
$\ip{p, p, p}$ is the octonionic determinant of $(A, B)$.
\end{theorem}

\begin{proof}
Since $a_{-x}$ is the conjugate of $a_x$ and $W_{-x} = W_x^*$, the matrix $A$ is hermitian,
and $B^*$ is the sum of $a_x W_x$ over the plane $P_{-1}$. The nine matrices $W_x$ with
$x \in P_k$ are orthogonal for the inner product $\tr(M^* N)$, so they are linearly independent, and
the map is bijective. It sends $e_0$ to $\Id$.

Now compare the cubic form \eqref{eq:cubic} with Lemma~\ref{lem:pairdet}. By
Lemma~\ref{lem:planes}, $\det A$, $\det B$ and $\det B^*$ contribute all the points, and all the
lines that lie in one of the three planes. For the other lines, expand
\[
  -\tr(A B B^*) = - \sum a_x a_y a_z \tr(W_x W_y W_z),
\]
where $x, y, z$ run over $P_0$, $P_1$, $P_{-1}$ respectively. By \eqref{eq:weyl}, the trace is $0$
unless $x + y + z$ has coordinates $b = c = 0$. In that case $x + y + z = 0$, and $L = \{x, y, z\}$
is a line that meets all three planes. Take the direction $d = y - x$, so that $a(d) = 1$. Since
$[x, y] = [x, d]$ and $W_{x+y} = W_{-z} = W_z^{-1}$, \eqref{eq:weyl} and Lemma~\ref{lem:phase} give
\[
  W_x W_y W_z = \omega^{q(x) + q(y) + q(z) + [x,d]}\, \Id = \varphi(L)\, \Id .
\]
So the coefficient of $a_x a_y a_z$ is $-3\varphi(L)$. Every such line occurs exactly once. Hence
the two cubic forms are equal.

Both algebras are defined by the same formulas \eqref{eq:product} from the cubic form and
the identity. So the map is an isomorphism of algebras, and it preserves the trace. This also proves
Theorem~\ref{thm:albert}.
\end{proof}


\end{document}